\documentclass[11pt, final]{amsart}

\usepackage{a4wide}
\usepackage{amsmath,amssymb,mathtools,microtype}
\usepackage[hidelinks]{hyperref}

\usepackage{showkeys}

\usepackage[giveninits=true,doi=false,isbn=false,url=false,eprint=false]{biblatex}
\newtheorem{theorem}{Theorem}[section]
\newtheorem{lemma}[theorem]{Lemma}
\newtheorem{proposition}[theorem]{Proposition}

\theoremstyle{definition}
\newtheorem{definition}[theorem]{Definition}
\newtheorem{remark}[theorem]{Remark}

\numberwithin{equation}{section}
\newcommand{\R}{\mathbb R}
\newcommand{\e}{\varepsilon}
\newcommand{\dd}{\,\mathrm d}
\newcommand{\cb}{\overline c_\alpha}

\DeclareMathOperator{\Div}{div}
\allowdisplaybreaks[1]

\title[Convergence of time-fractional Allen--Cahn]
 {The sharp-interface limit of the time-fractional Allen--Cahn equation}

\author[D. De Gennaro]{Daniele De Gennaro}
\address{Dipartimento di Matematica, Universit\`{a} degli Studi di Milano, Via Saldini 50, I-20133 Milano (MI), Italy}
\email{daniele.degennaro@unimi.it}
\date{}
\hypersetup{
 pdftitle={The sharp-interface limit of the time-fractional Allen-Cahn equation},
 pdfauthor={Daniele De Gennaro}
}

\begin{document}
\begin{abstract}
In this note we prove convergence of a rescaled time-fractional Allen--Cahn equation to motion by a power of the mean curvature in the level-set viscosity sense. We construct sub- and supersolutions by correcting the one-dimensional profile to account for the nonlocality of the time-fractional operator. This procedure yields a different coefficient in the limiting velocity law from the one suggested by the uncorrected profile in \cite{DNV}.
\end{abstract}

\maketitle
\section{Introduction}

Evolution equations involving fractional derivatives in time
arise naturally in the description of phenomena in which
the evolution of a system depends on its past states.
In particular, fractional derivatives provide a convenient
way of incorporating memory effects and anomalous transport
into classical evolution models. Such equations occur, for
instance, in the description of viscoelastic materials,
subdiffusive transport in heterogeneous porous media, and
diffusion processes on  fractal structures.
We refer to \cite{Podlubny99,MK00} for an account of the
origins, applications and mathematical theory of fractional
differential equations.

A particularly relevant notion of fractional derivative
in the study of evolution problems is the Caputo derivative   \cite{Caputo67}. Given $\alpha\in(0,1)$, we
denote by $\partial_t^\alpha$ the (unnormalized) Caputo
derivative, defined as
\[
 \partial_t^\alpha f(t)
 =\int_0^t\frac{f'(s)}{(t-s)^\alpha}\dd s.
\]
The main feature of this operator is its nonlocal dependence
on the entire past history of the solution. 
At the same time, the Caputo derivative  allows one to
prescribe initial conditions in the usual sense, making
it particularly suitable for initial-value problems
involving memory effects.

The nonlocal character in time of these equations requires
substantial modifications of the classical theory of
evolution equations. For  results in  the theory of weak solutions, regularity and
long-time behavior we refer to \cite{ACCM,Zacher19,AllCafVas}.

\subsection{The diffuse-interface equation.}
In recent years, considerable attention has been devoted
to the study of phase-field models involving fractional
derivatives in time. These models provide a natural
extension of classical phase-field equations when the
dynamics of phase separation are affected by memory
effects. An early and influential
contribution in this direction is the work   \cite{LiuChengWangZhao18}, where time-fractional
Allen--Cahn and Cahn--Hilliard models are introduced and
investigated from a numerical point of view. Their numerical
experiments also provide evidence of an underlying  modified mean curvature
motion (see, in particular, Section~5 of \cite{LiuChengWangZhao18}).  We refer to \cite{LiuChengWangZhao18} for additional motivations and further bibliography. 
The analytical properties of the time-fractional
Allen--Cahn equation have subsequently been investigated
in  detail. For instance, see  \cite{DYZ20,TYZ19}.

A natural question in this context is whether, as in the
classical theory of phase-field models, a geometric
evolution can be recovered in the sharp-interface limit.
Indeed, one of the most celebrated connections between
phase-field models and geometric evolutions is provided
by the Allen--Cahn equation \cite{AC79},
\[
 \partial_t u=\Delta u-\frac{1}{\e^2}W'(u),
\]
where $W$ is a double-well potential and $\e$ is a small
parameter measuring the thickness of the transition layer.

The convergence of the Allen--Cahn equation to the mean
curvature flow (in short, MCF) as $\e\to0$ has been rigorously established
in different frameworks. We refer to \cite{Chen92,dMS95,NPV93}
for classical results concerning the formation and
propagation of  interfaces, to \cite{EvaSonSou}
for convergence to the level-set flow, and to
\cite{Ilmanen93,Ton03} for convergence of the associated
diffuse-interface energy measures to a mean curvature flow in the sense of Brakke. More recently,
 \cite{Tashiro25} refined Ilmanen's approach
and established that the limiting evolution also
satisfies a generalized BV-flow formulation in the
sense of Stuvard and Tonegawa \cite{StuTon}. 

For the time-fractional Allen--Cahn equation, the numerical evidence in \cite{LiuChengWangZhao18} was followed by a connection with geometric evolution
established at the formal level in \cite{DNV}. More precisely, given
$\alpha\in(0,1)$ and $\e>0$, the authors  consider the
 rescaled equation
\begin{equation}\label{intro:tfAC}
 \mathcal L_\e u
 :=\e^{\alpha-1}\partial_t^\alpha u
 -\Delta u+\frac{1}{\e^2}W'(u)=0
 \qquad\text{in }\R^N\times(0,T),
\end{equation}
where $W(u)=\frac14(1-u^2)^2$. A formal asymptotic
computation for spherical interfaces suggests that the
limiting evolution is the motion by the power $1/\alpha$
of the mean curvature. More precisely, for a smooth
interface with inward normal velocity $V$ and mean
curvature $H$, one expects a relation of the form
\begin{equation}\label{intro:pMCF}
     c_\alpha V^\alpha=H,
\end{equation}
for $c_\alpha>0$, 
at least for evolving balls or in  the mean-convex regime. This geometric evolution is known in the literature as  motion by powers of the mean curvature, or power
mean curvature flow (pMCF in short).

What makes this connection particularly interesting is
that, despite the nonlocal character in time of
\eqref{intro:tfAC}, the limiting geometric evolution is
local in time. The memory effect manifests itself
instead through a nonlinear  modification of the velocity compared to the MCF.

The pMCF   is a natural
generalization of the classical MCF.
Smooth evolutions of convex hypersurfaces have been
studied by Schulze \cite{Schulze,Schulze06}, extending
classical results for mean curvature flow
\cite{Huisken84}. In \cite{IS95}, the level-set theory
of geometric evolutions was extended to account for
nonlinear dependence on the curvature tensor, thus
including the pMCF. In particular, this framework
provides existence, uniqueness and comparison for
the corresponding viscosity solutions, even when
the evolving hypersurfaces develop singularities.

Besides phase-field approximations, a natural approach
to approximating weak solutions to the pMCF is provided
by suitable generalizations of the minimizing movements
scheme introduced in \cite{ATW93,LS}. In this context,
we refer to \cite{BK25} for the existence of minimizing
movements solutions and their consistency with smooth
evolutions. Building upon the connection between
minimizing movements and viscosity solutions established in  \cite{Chambolle04} for the mean curvature
flow, in \cite{DG25} we proved the convergence of a
generalized minimizing movements scheme to level-set
solutions of a broad class of nonlinear and possibly
nonlocal curvature flows, which includes the evolution
considered in the present note.

\subsection{Statement of the main result.}
The aim of this note is to rigorously justify the connection
between \eqref{intro:tfAC} and the pMCF suggested in \cite{DNV}.
More precisely, we prove convergence of the solutions to
\eqref{intro:tfAC} to the level-set formulation of the pMCF
with power $1/\alpha$. In doing so, we identify a different
constant in the velocity law from the one suggested in
\cite{DNV}, which arises naturally from the construction of
a suitable correction of the one-dimensional profile. This difference is essentially due to the nonlocality of the evolution considered. 

To state our main result, we denote by $\gamma$ the increasing
solution to
\[
 \gamma''=W'(\gamma)\quad\text{in }\R,\qquad
 \gamma(0)=0,\qquad
 \lim_{z\to\pm\infty}\gamma(z)=\pm1.
\]
The precise formulation for the geometric evolution we recover in  the sharp-interface limit is the  following one. Given a set $E\subset\R^N$, we denote by $d_E$ its signed
distance function. Starting from a bounded open set $E_0\subset\R^N$, a smooth pMCF satisfies, for the constant $\cb>0$ defined in \eqref{eq:c},
\begin{equation}\label{intro:flow}
 \cb G(V)=H_{E_t},\qquad \text{on }\partial E_t,
\end{equation}
where $G(v)=|v|^{\alpha-1}v$ for $v\ne0$ and $G(0)=0$. Here $V$ is the inward normal velocity and $H_E$ is the scalar mean curvature with respect to the outward normal, equal to $N-1$ on the unit sphere.

In order to account for the possible formation of
singularities along the evolution, we consider the
level-set formulation of \eqref{intro:flow} provided by \cite{IS95}. This generalizes the classical framework of viscosity solutions to the MCF introduced by \cite{ES91,CGG91}. We refer to \cite{Mor-matrix} for a modern introduction to the topic.

Namely,
representing the evolving sets as sublevel sets of
a function $\phi$, we consider the equation
\begin{equation}\label{intro:ls}
\begin{cases}
    &\partial_t\phi
 =
 |\nabla\phi|\,G^{-1}\left(
 \frac1{\cb}\Div\frac{\nabla\phi}{|\nabla\phi|}
 \right),\\
 &\phi(\cdot,0)=\phi_0
\end{cases}
\end{equation}
where $G^{-1}(s)=\operatorname{sgn}(s)|s|^{1/\alpha}$ and $\phi_0\in BUC(\R^N)$ satisfies $\{\phi_0<0\}=E_0$.
Our main result reads as follows.

\begin{theorem}\label{thm:main}
 Let $E_0\subset\R^N$ be a nonempty bounded open set, and let $u_\e$ be the unique
 mild solution to \eqref{intro:tfAC} with initial datum
 \[
  u_\e(\cdot,0)=\gamma(d_{E_0}/\e).
 \]
 Let $\phi$ be the level-set solution to
 \eqref{intro:ls}.
 Then, as $\e\to0$,
 \begin{equation*}
 \begin{split}
      u_\e&\to-1,
  \quad\text{locally uniformly on }\{\phi<0\},\\
  u_\e&\to1, \ \ \,\quad 
  \text{locally uniformly on }\{\phi>0\}.
 \end{split}
 \end{equation*}
 In particular, if $E_0$ is  non-fattening and $E_t$ is the level-set solution to \eqref{intro:pMCF}, then 
 $\{u_\e(\cdot,t)=0\}$ Kuratowski converges 
to $E_t=\{\phi(\cdot,t)=0\}$ as $\e\to0$.
\end{theorem}

\subsection{Comments on the proof.}
Let us comment on the main steps in the proof
of Theorem~\ref{thm:main}.
In analogy with the classical theory of the Allen--Cahn
equation (see \cite{Chen92,EvaSonSou}) and the formal methods of \cite{DNV,NPV93}, one would
naturally look for sub- and supersolutions to
\eqref{intro:tfAC} of the form
\[
 u_\e(x,t)=\gamma(d(x,t)/\e),
\]
where $d$ is the signed distance function from a smooth
evolving hypersurface, possibly suitably modified.

For simplicity, consider a smooth convex hypersurface moving
with positive inward normal velocity $V$.
The leading-order contribution
of the Caputo derivative is formally\footnote{See Section \ref{sec:corrector} for details.} given by
\[
 \e^\alpha\partial_t^\alpha\gamma(d/\e)
 \simeq V^\alpha F_1(d/\e),\qquad
 F_1(d/\e):=\int_0^\infty
 \gamma'(d/\e-\lambda)\lambda^{-\alpha}\dd\lambda.
\]
On the other hand, using the equation satisfied by
$\gamma$, the spatial
contribution reduces to
\[
 -\e\Delta\gamma(d/\e)
 +\e^{-1}W'(\gamma(d/\e))
 =-\gamma'(d/\e)\Delta d.
\]
Thus, close to the interface, one is led to the formal
expansion
\begin{equation}\label{intro:expansion}
 \e\mathcal L_\e(\gamma(d/\e))
 \simeq V^\alpha F_1(d/\e)-H\gamma'(d/\e).
\end{equation}

The main difference with respect to the classical
Allen--Cahn equation is that the leading-order temporal
and spatial contributions are no longer proportional
as functions of the rescaled distance $z$. Indeed,
while $\gamma''(0)=0$, it holds
\[
 F_1'(0)=\int_0^\infty
 \gamma''(-\lambda)\lambda^{-\alpha}\dd\lambda>0.
\]
In particular, $F_1$ and $\gamma'$ are not proportional
 locally around the origin. As a consequence, the
two terms in \eqref{intro:expansion} cannot be balanced in a transition region $\{|z|\le c\}$ 
by  prescribing
a suitable relation between $V$ and $H$.
Evaluating \eqref{intro:expansion} at $d=0$, as in
the formal computation of \cite{DNV}, is not enough to produce a barrier.

To overcome this difficulty, we introduce a correction
of order $\e$ to the profile $\gamma$. More precisely,
in the case of positive velocity, we consider profiles
of the form
\[
 \gamma(z)+\e V^\alpha p(z),
\]
where $p$ solves the linearized equation
\begin{equation}\label{intro:corrector}
 -p''+W''(\gamma)p=c\gamma'-F_1
 \qquad\text{in }\R,
\end{equation}
with $p(\pm\infty)=0$.
Differentiating the profile equation gives $\gamma'''=W''(\gamma)\gamma'$, so $\gamma'$ belongs to the kernel of the linearized operator. The solvability condition for
\eqref{intro:corrector} therefore reads
\[
 \int_\R(c\gamma'-F_1)\gamma'\dd z=0.
\]
This determines $c=\cb$ in \eqref{intro:flow}. With the corrector, the leading term in \eqref{intro:expansion} becomes
\[
 \big(\cb V^\alpha-H\big)\gamma'(z).
\]
The use of correctors in the study of sharp-interface
limits is classical; we refer to \cite{Chen92,dMS95,AHM08}
in the context of local phase-field equations and to
\cite{IS09,HP26} for equations involving nonlocal
diffusion operators. 
In particular, our computations for the linearized operator and the coefficient $\cb$ are inspired by \cite{IS09}.

We then follow the
approach of \cite{EvaSonSou} and look for local barriers built starting from the corrected profile. 
Since the equation is nonlocal in time, in order to use a comparison principle we need to compare the whole past evolution of a barrier and a solution.
 
In this regard,
a crucial observation is that the leading-order
contribution of the rescaled Caputo derivative can
be determined from the recent history of the profile. This will be made precise in Lemma \ref{lem:caputo}.
More precisely, at positive times the contribution
of the remote past is negligible in the limit
$\e\to0$. 

A further difficulty, specific to the nonlocal
character  of \eqref{intro:tfAC}, is that
the contribution of the Caputo derivative may persist away from the interface.
Indeed, assume that a  point $x$ is crossed  by the interface at time $t_x>0$.
Then, formally,
\[
 \partial_t\gamma(d(x,\cdot)/\e)
 \rightharpoonup 2\delta_{t_x},
\]
so that the classical time derivative concentrates
on the moving interface. For each fixed $t>t_x$ one expects
\[
 \partial_t^\alpha\gamma(d(x,t)/\e)
 \to\frac{2}{(t-t_x)^\alpha}.
\]
Thus, even when the spatial contribution is exponentially
small (away from the moving interface), the Caputo derivative quantitatively retains information on
the previous passage of the interface. This makes it difficult to order a barrier and the solution on the parabolic boundary.
In Lemma \ref{lem:relax} we
prove $|u_\e\mp1|\le C\e^{1+\alpha}$ locally in the regions where $u_\e\to\pm1$. This error is smaller than the order-$\e$ vertical shift of the profile used in the barrier.
These estimates allow us to construct the barrier and apply comparison with ordered histories.

Another difficulty arises from enforcing the initial datum, for which we consider a family of shrinking spheres. The crucial observation is that the forcing of order $t$ usually employed is not enough.
Indeed, every Lipschitz function $f(t)$ satisfies 
$\partial_t^\alpha f(t)=O(t^{1-\alpha})$ as $t\to 0$, whereas
$\partial_t^\alpha(t^\alpha)=\Gamma(1+\alpha)\Gamma(1-\alpha)>0$. This motivates the choice of $t^\alpha$ in the initial barrier. We refer to \cite{GN17,Namba18}
for similar constructions in the context of viscosity solutions of time-fractional equations.

The proof of the main result follows the approach of \cite{EvaSonSou}. When the viscosity test has nonvanishing spatial gradient, we use the equivalence between viscosity tests and geometric barriers in \cite{BarSou,BN98,BDL03} to construct a local distance barrier.
At a contact point with zero spatial gradient, we use shrinking balls as  barriers. Their radius essentially follows the power law \eqref{intro:pMCF} and exactly coincides  with the admissibility condition of test functions in the viscosity theory of  \cite{IS95}.

The note is structured as follows. In Section \ref{sec:prelim} we introduce the notation and recall some results for time-fractional evolution equations. Section \ref{sec:visco} fixes the notion of viscosity solutions used in the note. The main technical part of the note is contained in Sections~\ref{sec:corrector} and~\ref{sec:barrier}. The final Section \ref{sec:proof-main} contains the proof of the main result.

\section{Preliminaries}\label{sec:prelim}
In this section we set the notation and recall some preliminary material.

\subsection{Notation}

Throughout the note we fix $N\ge2$, $\alpha\in(0,1)$, $\e>0$ and $T>0$.  Given a real number $x\in\R$ we will denote 
\[
x_\pm=\max\{\pm x ,0\}.
\]
Throughout, $\Omega$ denotes a bounded open subset of $\R^N$.

If $E\subset\R^N$ is a bounded open set, we define its signed distance function by
\[
 d_{E}(x):=\operatorname{dist}(x,E)-\operatorname{dist}(x,\R^N\setminus E).
\]

\subsection{The time-fractional Allen--Cahn equation}
For simplicity we only consider the standard double-well potential
\[
 W(s)=\frac14(1-s^2)^2.
\]
We denote by $\gamma$ the unique increasing solution of
\[
\begin{cases}
    \gamma''=W'(\gamma),\\
    \gamma(0)=0,\qquad
 \lim_{z\to\pm\infty}\gamma(z)=\pm1.
\end{cases} 
\]
For the potential under consideration it holds 
\[
\gamma(z)=\tanh(z/\sqrt2)\in(-1,1).
\]
Let us  recall for later use that $\gamma'>0$, $\gamma'$ is even, $\int_\R\gamma'\dd z=2$, and $|\gamma''|\le\sqrt2\,\gamma'$. 

For an absolutely continuous function $f:[0,T]\to\R$, we use the (unnormalized) Caputo derivative\footnote{In the literature usually one considers $\frac{1}{\Gamma(1-\alpha)}\partial_t^\alpha $ as the Caputo time derivative. For instance, in \cite{ACCM} this operator is denoted $cD^\alpha_t$. Clearly, up to a change in the constant $\overline c_\alpha$ in \eqref{eq:c} the result is unchanged.}
\[
 \partial_t^\alpha f(t):=\int_0^t f'(s)(t-s)^{-\alpha}\dd s,
 \qquad\text{for a.e. }t\in(0,T).
\]
The diffuse-interface evolution equation we consider is the following
\begin{equation*}\tag{tfAC}\label{eq:tfAC}
 \mathcal L_\e u:=\e^{\alpha-1}\partial_t^\alpha u-\Delta u+\e^{-2}W'(u)=0
 \qquad\text{in }\R^N\times(0,T).
\end{equation*}

\subsection{Mild solutions}
In this section we closely follow \cite[Section 2]{ACCM}. 
Recall that the (unnormalized) Riemann--Liouville kernel of order $1-\alpha$ is defined as 
\[
 g_{1-\alpha}(t):=t^{-\alpha}\chi_{\{t>0\}}.
\]
For a locally integrable function $v$ extended by zero to negative times,
its Riemann--Liouville derivative is the distribution
\[
 D_{RL}^\alpha v:=\partial_t(g_{1-\alpha}*v),
\]
where $*$ denotes convolution in the time variable. If $f\in AC([0,T])$, then
\begin{equation}\label{eq:caputo-rl}
 \partial_t^\alpha f=D_{RL}^\alpha(f-f(0)),
\end{equation}
where $f-f(0)$ is extended by zero for $t<0$, see, for instance, \cite[Definition 3.4 and Proposition 3.6]{LL}.

For $w\in C(\overline\Omega\times[0,T])$ with $w_0=w(\cdot,0)$, we define the Caputo derivative in the  distributional sense as 
\begin{equation}\label{eq:weak-caputo}
 \partial_t^\alpha w:=
 \partial_t\left(g_{1-\alpha}*\big[(w-w_0)\chi_{\{t>0\}}\big]\right)
 \quad\text{in }\mathcal D'(\Omega\times(0,T)).
\end{equation}
For later use, if $f\in AC([0,T])$ and Lipschitz in a neighbourhood of $t>0$, integration by parts gives
\begin{equation}\label{eq:IPP}
 \partial_t^\alpha f(t)=\alpha\int_0^\infty
 \frac{f(t)- f(t-s)}{s^{1+\alpha}}\dd s,
\end{equation}
where $f$ is extended by $f(0)$ to negative times. See also \cite{AllCafVas}.

We now define the notion of mild solution to \eqref{eq:tfAC}, following \cite{ACCM}.
We consider  
the Banach space $BUC(\R^N)$ of bounded uniformly continuous functions. The heat semigroup is strongly continuous, positive and analytic on $BUC(\R^N)$; see, for example, \cite[Chapter 2]{Pazy83}. In particular, its generator
\[
 A_\e:=\e^{1-\alpha}\Delta,
\]
is a sectorial operator on $BUC(\R^N)$.

Choose  $F\in C^\infty(\R)\cap\operatorname{Lip}(\R)$ such that 
\[
F = W' \text{ in }[-2,2], \qquad F\in L^\infty(\R).
\]
Define
\[
 f_\e(s):=-\e^{1-\alpha}\frac{F(s)}{\e^2}=-\frac{F(s)}{\e^{1+\alpha}}.
\]
We first consider this version of \eqref{eq:tfAC} to be solved in $BUC(\R^N)$
\begin{equation}\label{eq:abstract-AC}
\begin{cases}
\partial_t^\alpha u=A_\e u+f_\e(u),\\
 u(0)=u_0\in BUC(\R^N).
\end{cases}
\end{equation}
For the sectorial operator $A_\e$ defined above, consider   the Mittag--Leffler function
\[
 E_{\alpha,\beta}(z):=\sum_{j=0}^\infty\frac{z^j}{\Gamma(\alpha j+\beta)}
\]
 and the corresponding operator-valued functions defined by functional calculus, as in \cite[Lemma 2.1]{ACCM}. Since the kernel in \eqref{eq:weak-caputo} is unnormalized, we set
\begin{align*}
 S_\e(t)&=E_{\alpha,1}\!\left(\frac{t^\alpha A_\e}{\Gamma(1-\alpha)}\right),\\
 K_\e(t)&=\frac{t^{\alpha-1}}{\Gamma(1-\alpha)}
 E_{\alpha,\alpha}\!\left(\frac{t^\alpha A_\e}{\Gamma(1-\alpha)}\right),\qquad t>0,
\end{align*}
and $S_\e(0)=I$, where $I$ is the identity on $BUC(\R^N)$.

\begin{definition}\label{def:tfac-sol}
    A function $u\in C([0,T];BUC(\R^N))$ is called a mild solution to  \eqref{eq:abstract-AC} if
\begin{equation}\label{eq:mild}
 u(t)=S_\e(t)u_0+\int_0^tK_\e(t-s)f_\e(u(s))\dd s
 \qquad \text{for }0\le t\le T.
\end{equation}
\end{definition}
The existence and  uniqueness theory for this  problem is developed in \cite[Theorems 1.2--1.4]{ACCM}. We record the consequence needed below.

\begin{proposition}[Mild well-posedness and comparison]\label{prop:mild-existence}
For every $u_0\in BUC(\R^N)$, the problem \eqref{eq:abstract-AC} has a unique global mild solution $u_\e\in C([0,\infty);BUC(\R^N))$. Moreover, if $u_0,v_0\in BUC(\R^N)$ satisfy $u_0\le v_0$ and $u_\e,v_\e$ are the corresponding mild solutions, then
\[
 u_\e\le v_\e
 \qquad\text{on }\R^N\times[0,\infty).
\]
In particular, if $-1\le u_0\le1$, then
\[
 -1\le u_\e\le1
 \qquad\text{on }\R^N\times[0,\infty),
\]
and thus $u_\e$ is a mild solution to \eqref{eq:tfAC}.
\end{proposition}

\begin{proof}
Local existence, uniqueness and the continuation criterion follow from
\cite[Theorems 1.2--1.4]{ACCM}. Since $f_\e$ is bounded, \eqref{eq:mild} and the bounds of \cite[Lemma 2.1]{ACCM} give a finite bound on $\|u_\e(t)\|_\infty$ on every finite time interval. The solution therefore exists globally.
To establish the comparison principle, we rewrite the
equation as
\[
 \partial_t^\alpha u=(A_\e-\mu I)u+(f_\e(u)+\mu u),
\]
where $\mu>0$ is chosen sufficiently large so that
$s\mapsto f_\e(s)+\mu s$ is nondecreasing.
Since $(A_\e-\mu I)$ has a positive resolvent on the positive real axis, comparison
follows from \cite[Theorem 1.10(a) and Propositions
5.1 and 5.3]{ACCM}.
Comparison with the constant solutions $\pm1$ then
yields $|u_\e|\le1$ whenever $|u_0|\le1$.
\end{proof}

Hereafter we refer to mild solutions simply as solutions. The following lemma gives their distributional formulation.

\begin{lemma}\label{lem:mild-weak}
Let $u_\e$ be the solution to \eqref{eq:tfAC} with   $u_0\in BUC(\R^N)$, $|u_0|\le1$. Then
\begin{equation}\label{eq:mild-weak-identity}
 \e^{\alpha-1}\partial_t^\alpha u_\e-\Delta u_\e+\e^{-2}W'(u_\e)=0
 \quad\text{in }\mathcal D'(\R^N\times(0,T)).
\end{equation}
\end{lemma}

\begin{proof}
Taking the Laplace transform of \eqref{eq:mild}
and using the identities established in the proof of
\cite[Proposition 2.4]{ACCM}, we obtain
\[
 \Gamma(1-\alpha)\big(\lambda^\alpha\widehat u_\e(\lambda)
 -\lambda^{\alpha-1}u_0\big)
 =A_\e\widehat u_\e(\lambda)
 +\widehat{f_\e(u_\e)}(\lambda).
\]
Since $A_\e=\e^{1-\alpha}\Delta$, the conclusion follows
by testing against spatial test functions and
using the injectivity of the Laplace transform
together with \eqref{eq:weak-caputo}.
\end{proof}

\subsection{Local comparison with ordered histories}
We record a technical result concerning a localized comparison principle.  It is reminiscent of classical comparison results. See for instance \cite[Theorem 1]{Luc09}.

\begin{lemma}\label{lem:comparison}
Let $0\le a<b\le T$, and let $w\in C(\overline\Omega\times[0,b])$ satisfy
\[
 \e^{\alpha-1}\partial_t^\alpha w-\Delta w+fw\le0
 \qquad\text{in }\mathcal D'(\Omega\times(a,b)),
\]
where $f\in C(\overline\Omega\times[a,b])$. Assume that
\[
 w\le0
 \quad\text{on }(\overline\Omega\times[0,a])
 \cup(\partial\Omega\times[a,b]).
\]
Then $w\le0$ on $\overline\Omega\times[0,b]$.
\end{lemma}

\begin{proof}
Extend $w$ constantly to negative times, setting $w(x,t)=w(x,0)$ for $t<0$. Choose nonnegative smooth mollifiers $\rho_h^x$ and $\rho_h^t$, with integral one and supports contained respectively in $B_h(0)$ and $(0,h)$, and define the space--time mollification by
\[
 w_h(x,t):=\int_{B_h(0)}\int_0^h
 \rho_h^x(y)\rho_h^t(s)w(x-y,t-s)\dd s\dd y.
\]
Set
\[
     \Omega_{-2h}:=\{x\in\Omega:\operatorname{dist}(x,\partial\Omega)>2h\}.
\]
We note that the weak Caputo derivative \eqref{eq:weak-caputo} is the time derivative of a  convolution in time. Thus, it commutes with the mollifications defined above. 
For every fixed $b'\in(a,b)$, for $h$ small enough we deduce 
\begin{equation}\label{eq:moll-eq}
    \e^{\alpha-1}\partial_t^\alpha w_h-\Delta w_h+fw_h\le \|fw_h-(fw)_h\|_{L^\infty}=:r_h
 \qquad\text{in }\Omega_{-2h}\times(a+h,b').
\end{equation}
We then note that the commutator $fw_h-(fw)_h$ converges uniformly to zero as $h\to 0$ by uniform continuity of $f$ and $w$.

Since $w\le 0$ on the set $(\overline\Omega\times[0,a])
 \cup(\partial\Omega\times[a,b])$ and $w$ is uniformly continuous, we find   $0 \le \eta_h\in \R$, with $\eta_h\to0$ as $h\to 0$, such that
\[
 w_h\le\eta_h
 \quad\text{on }(\overline\Omega_{-2h}\times[0,a+h] )\cup  (\partial\Omega_{-2h}\times[a+h,b']).
\]
Choose $\lambda>0$ large so that
\[
 \e^{\alpha-1}\Gamma(1-\alpha)\lambda^\alpha
 >\|f_-\|_{L^\infty(\overline\Omega\times[a,b])}+1.
\]
Assume that $e^{-\lambda t}(w_h-\eta_h)$ has a positive maximum on $\overline\Omega_{-2h}\times[0,b']$. By the choice of $\eta_h$, it is attained at a point $(x_h,t_h)$ with $t_h>a+h$ and $x_h\in\Omega_{-2h}$. Put $m_h:=w_h(x_h,t_h)-\eta_h>0$. By maximality,
\[
 w_h(x_h,t_h)-w_h(x_h,t_h-s)
 \ge(1-e^{-\lambda s})m_h,
 \qquad\text{ for }s>0.
\]
For $t_h-s<0$, the same inequality follows  since $w_h(x_h,t_h-s)=w_h(x_h,0)\le0$ and $\eta_h\ge 0$. By the bound above,  applying \eqref{eq:IPP} to the mollified  $w_h$ therefore gives
\[
 \partial_t^\alpha w_h(x_h,t_h) \ge \alpha m_h \int_0^\infty(1-e^{-\lambda s})s^{-1-\alpha}\dd s
 =\Gamma(1-\alpha)\lambda^\alpha m_h,
\]
where  we used the definition of the Gamma function after integration by parts. 
Since $\Delta w_h(x_h,t_h)\le0$ by the maximality condition, evaluating \eqref{eq:moll-eq} at $(x_h,t_h)$ yields
\[
 \big(\e^{\alpha-1}\Gamma(1-\alpha)\lambda^\alpha
 -\|f_-\|_{\infty}\big)m_h
 \le r_h 
 +\|f_-\|_{L^\infty}\eta_h.
\]
The choice of $\lambda$ and the fact that $\eta_h,r_h\to0$ imply that $m_h\to 0$. Since $\lambda$ is fixed, passing to the limit $h\to 0$ gives $w\le0$ on $\overline\Omega\times[0,b']$. Letting $b'\to b$  concludes the proof.
\end{proof}

\section{Viscosity theory for the geometric flow}\label{sec:visco}
From now on we write $C$ for positive constants independent of $\e$ unless otherwise specified; their values may change from line to line. 

Recall that the limiting geometric evolution is the power mean curvature flow (pMCF). For a smooth evolution from $E_0$, the bounded open sets $E_t\subset\R^N$ satisfy

\begin{equation}\label{eq:pMCF}
\begin{split}
    &\cb G(V)=H_{E_t}, \qquad \text{on }\partial E_t, \text{ for }t>0\\
    &G(v)=|v|^{\alpha-1}v,
\end{split}
\end{equation}
where $G(0)=0$ and  $V$ is the inward normal velocity. 
The coefficient $\cb$ is defined as 
\begin{equation}\label{eq:c}
 \cb=
 \frac{\displaystyle\int_\R\int_0^\infty
 \gamma'(z)\,\gamma'(z-s)\,s^{-\alpha}\dd s\dd z}
 {\displaystyle\int_\R (\gamma')^2\dd z}>0.
\end{equation} 

\subsection{Viscosity solutions}

Let us briefly recall the relevant notion of level-set/viscosity solutions to the geometric evolution equation we are considering. We refer to \cite{IS95, DG25} for further material.

Consider a family of open sets $E_t$ evolving according to the pMCF. In the level-set formulation we write $E_t=\{\phi(\cdot,t)<0\}$ for $\phi\in BUC(\R^N\times[0,T])$. The inverse nonlinearity is
$$G^{-1}(h)=\operatorname{sgn}(h)|h|^{1/\alpha}$$
(with value zero at $h=0$).  By \cite{IS95}, the level-set equation satisfied by $\phi$ is
\begin{equation}\label{eq:ls}
\begin{cases}
    \partial_t\phi=|\nabla\phi|\,G^{-1}\!\left(
 \frac1{\cb}\Div\frac{\nabla\phi}{|\nabla\phi|}\right)\\
  \phi(\cdot,0)=\phi_0
\end{cases}, 
\end{equation}
where the function $\phi_0\in BUC(\R^N)$ satisfies $\{\phi_0<0\}=E_0.$
This equation admits solutions in the viscosity sense by  \cite{IS95}. We briefly recall the notion used below. For $p\in\R^N\setminus\{0\}$ and a real symmetric $N\times N$ matrix $X$, put
\[
 \mathcal H(p,X)=-|p|G^{-1}\!\left(\frac{\operatorname{tr}[(I-p\otimes p/|p|^2)X]}{\cb |p|}\right),
\]
where $I$ is the identity matrix.   The operator $\mathcal H$ is continuous for $p\ne0$, degenerate elliptic (nonincreasing in $X$), and geometric, that is  $\mathcal H(\lambda p,\lambda X+\mu p\otimes p)=\lambda\mathcal H(p,X)$ for $\lambda>0$, $\mu\in\R$. In particular it satisfies the assumptions  of \cite{IS95}.
Since the operator $\mathcal H$ is more singular at $p=0$ than the one corresponding to the usual MCF, we need to consider a modified notion of viscosity solution introduced in  \cite{IS95}.

We first need to specify a suitable subclass of test functions.

\begin{definition}
\label{def:admissible}
Let $\mathcal F_\alpha$ be the class of functions
$\ell\in C^2([0,\infty))$ satisfying
\begin{equation}\label{eq:prop-ell}
        \ell(0)=\ell'(0)=\ell''(0)=0,\quad
 \ell''(r)>0\quad\text{for }r>0, \quad 
 \lim_{r\to 0}\frac{\ell'(r)}{r^{1/\alpha}}=0.
\end{equation}
A function $\varphi\in C^2$ is said to be
admissible if, at every point $(x_0,t_0)$
such that $\nabla\varphi(x_0,t_0)=0$, there exist
$\ell\in\mathcal F_\alpha$ and a nonnegative function
$\omega\in C([0,\infty))$, with $\omega(s)=o(s)$ as
$s\to 0$, such that
\begin{equation}\label{eq:flat}
 \begin{split}
 &|\varphi(x,t)-\varphi(x_0,t_0)
 -\partial_t\varphi(x_0,t_0)(t-t_0)|\\
 &\qquad\le
 \ell(|x-x_0|)+\omega(|t-t_0|)
 \end{split}
\end{equation}
in a neighbourhood of $(x_0,t_0)$.
\end{definition}

This is \cite[Definition 1.1]{IS95} for the operator  $\mathcal H$. Indeed, the condition
\[
 \lim_{p\to0}
 \frac{\ell'(|p|)}{|p|}\mathcal H(p,\pm I)=0
\]
reduces to $\ell'(r)=o(r^{1/\alpha})$, since
\[
 |\mathcal H(p,\pm I)|
 =\left(\frac{N-1}{\cb}\right)^{1/\alpha}
 |p|^{1-1/\alpha}.
\]
In particular, every $\ell\in\mathcal F_\alpha$
satisfies
\[
 \ell(r)=o(r^{1+1/\alpha})
 \qquad\text{as }r\to 0.
\]
We then recall the notion of viscosity solutions that we will be considering in the following.

\begin{definition}\label{def:viscosity}
Let $\mathcal U\subset\R^N\times(0,\infty)$ be open. 
An upper semicontinuous function
$v:\mathcal U\to\R$ is a viscosity subsolution
of \eqref{eq:ls} if, for every admissible test
function $\varphi$ and every local maximum point
$(x_0,t_0)$ of $v-\varphi$, it holds
\begin{equation}\label{eq:def-subsol}
 \begin{cases}
 \partial_t\varphi+
 \mathcal H(\nabla\varphi,D^2\varphi)\le0
 &\text{if }\nabla\varphi\ne0,\\
 \partial_t\varphi\le0
 &\text{if }\nabla\varphi=0,
 \end{cases}
\end{equation}
where all derivatives are evaluated at $(x_0,t_0)$.

A lower semicontinuous function
$v:\mathcal U\to\R$ is a viscosity supersolution
of \eqref{eq:ls} if, for every admissible test
function $\varphi$ and every local minimum point
$(x_0,t_0)$ of $v-\varphi$, it holds
\[
 \begin{cases}
 \partial_t\varphi+
 \mathcal H(\nabla\varphi,D^2\varphi)\ge0
 &\text{if }\nabla\varphi\ne0,\\
 \partial_t\varphi\ge0
 &\text{if }\nabla\varphi=0.
 \end{cases}
\]

A continuous function is a viscosity solution
of \eqref{eq:ls} if it is both a viscosity
subsolution and a viscosity supersolution.
\end{definition}

We refer to \cite[Definition 1.2]{IS95} for the
general formulation. Since $\mathcal H$ satisfies
the  assumptions of
\cite{IS95}, the comparison principle
\cite[Theorem 1.7]{IS95} applies. Moreover, for
every initial datum
$\phi_0\in BUC(\R^N)$ and every $T>0$, there exists a unique
viscosity solution
\[
 \phi\in BUC(\R^N\times[0,T])
\]
of \eqref{eq:ls} with $\phi(\cdot,0)=\phi_0$,
by \cite[Theorem 1.8]{IS95}. Since the equation is geometric, by \cite[Proposition 1.6]{IS95} the sets  $\{\phi(\cdot,t)<0\}$ are independent from the choice of $\phi_0$.

\begin{definition}
    We define the level-set flow $E_t$ starting from an initial datum $E_0$ as above as 
    \[
    E_t=\{\phi(\cdot,t)<0\},
    \]
    where $\phi$ it the unique viscosity solution to \eqref{eq:ls}.
\end{definition}

\begin{definition}\label{def:nonfattening}
We say that a set $E_0$ is non-fattening if  
$\{\phi(\cdot,t)=0\}$ has empty interior in $\R^N$ at every time, where $\phi$ is the viscosity solution to \eqref{eq:ls}.
\end{definition}

\section{The profile corrector}\label{sec:corrector}

For a constant velocity $v\in\R$ and $z\in\R$ set
\begin{equation}\label{eq:F-signed}
 F_v(z)=\int_0^\infty \gamma'(z-vs)\,v s^{-\alpha}\dd s.
\end{equation}
Thus $F_0=0$ and, since  $\gamma'$ is even,
\begin{equation}\label{eq:F-signed-2}
 F_v(z)=(v_+)^\alpha F_1(z)-(v_-)^\alpha F_1(-z),
 \qquad v_\pm=\max\{\pm v,0\}.
\end{equation}
We also note that, for every $z\in\R$ and $L>0$, it holds 
\begin{equation}\label{eq:tail-F1}
    0\le F_1(z) - \int_0^L \gamma'(z-s)s^{-\alpha} \dd s\le 2L^{-\alpha}.
\end{equation}
This follows from $\int_{\R} \gamma'=2$. 
Thus,  $F_1$ is bounded and tends to zero as $|z|\to\infty$. Its smoothness follows by 
differentiation under the integral. The same decay holds for $F_v$ uniformly for bounded $v$ by \eqref{eq:F-signed-2}.

We can define the corrector to the profile.
\begin{lemma}\label{lem:p}
 There exists a smooth function $p:\R\to\R$, with $p(0)=0$, such that $p$, $p'$ and $p''$ tend to
 zero as $|z|\to\infty$ and
 \begin{equation}\label{eq:p}
 -p''+W''(\gamma)p=\cb\,\gamma'-F_1.
 \end{equation}
\end{lemma}

\begin{proof}
Since $\gamma '''= W''(\gamma)\gamma'$, the substitution $p=\gamma'w$ in \eqref{eq:p} gives
\[
 -((\gamma')^2w')' = \gamma' (\overline c_\alpha \gamma' - F_1).
\]
By \eqref{eq:c}, $\int_\R \gamma' (\overline c_\alpha \gamma' - F_1)=0$. We can therefore solve the equation by choosing
 \[
 w(0)=0,\qquad
 w'(z)=\frac1{\gamma'(z)^2}\int_z^\infty \gamma'(s)\big(\overline c_\alpha \gamma'(s) - F_1(s)\big)\dd s.
 \]
 We then show the remaining bounds. 
 For $z\ge0$, the exponential tails of $\gamma'$ give
 \[
  |\gamma'(z)w'(z)|
 \le C\sup_{s\ge z}|\cb\,\gamma'(s)-F_1(s)|\to0.
 \]
 For $z\le0$ the same conclusion follows
 by writing the tail integral as the negative of the integral over $(-\infty,z)$, using \eqref{eq:c}.
 By the explicit expression for $\gamma$,  for $0\le s\le z$ we get  $\gamma'(z)/\gamma'(s)\le C e^{-\sqrt2(z-s)}$. Integrating $w'$
 therefore bounds $|p(z)|$ by the convolution of a decaying exponential with the bounded function
 $|\gamma'w'|$, which tends to zero. The reflected estimate gives $p(z)\to0$ at $-\infty$. Since
 $|\gamma''|\le\sqrt2\gamma'$, we also have $p'\to0$, and \eqref{eq:p} gives the decay of
 $p''$.
\end{proof}

\begin{remark} 
We remark that the  coefficient $\cb$  
is strictly larger than the one obtained by the formal
asymptotic expansion in \cite{DNV}.
More precisely, in our notation, the velocity law
suggested in \cite{DNV} reads
\[
 c_\alpha V^\alpha=H,
 \qquad
 c_\alpha=\frac{F_1(0)}{\gamma'(0)}
 =\frac{1}{\gamma'(0)}
   \int_0^\infty\gamma'(-s)s^{-\alpha}\dd s.
\]
We show that for every $\alpha\in (0,1)$ it actually holds 
\[
 \cb>c_\alpha.
\]
To see this, introduce the probability measure $ \dd\mu(z):=
 \frac{\gamma'(z)^2}{\int_\R(\gamma')^2\dd z}\dd z$. 
By the definition of $\cb$ 
\[
 \cb=\int_0^\infty s^{-\alpha}
 \left(\int_\R
 \frac{\gamma'(z-s)}{\gamma'(z)}\dd\mu(z)\right)\dd s.
\]
Recalling that $\gamma(z)=\tanh(z/\sqrt2)$, we have
\[
 \frac{\gamma'(z-s)}{\gamma'(z)}
 =
 \frac{1}{
 \left(\cosh(s/\sqrt2)
 -\gamma(z)\sinh(s/\sqrt2)\right)^2}.
\]
For every $s>0$, the function
\[
 \tau\mapsto
 \left(\cosh(s/\sqrt2)
 -\tau\sinh(s/\sqrt2)\right)^{-2}
\]
is strictly convex on $(-1,1)$. Moreover, since
$\gamma$ is odd and $\mu$ is even, we have
$\int_\R\gamma(z)\dd\mu(z)=0$.
Hence, by  Jensen's inequality,
\[
 \int_\R\frac{\gamma'(z-s)}{\gamma'(z)}
 \dd\mu(z)
 >\frac{\gamma'(-s)}{\gamma'(0)}.
\]
The inequality is strict because the integrand is strictly convex in $\tau$ and $\gamma$ is nonconstant under $\mu$.
Integrating gives
\[
 \cb>
 \frac{1}{\gamma'(0)}
 \int_0^\infty\gamma'(-s)s^{-\alpha}\dd s
 =c_\alpha.
\]
\end{remark}

The following lemma identifies the leading-order term in the
Caputo derivative of the moving profile. We apply it below with $q$ being a smooth local barrier. The computation is
inspired by \cite[Section 2]{DNV}.

\begin{lemma}\label{lem:caputo}
 Let $0<\tau<a<b$, and let $q$ be $C^2$ on a neighbourhood of $\overline\Omega\times[a-\tau,b]$. Let $U_\e$ be uniformly bounded on $\overline\Omega\times[0,b]$ and absolutely continuous in time for each $x$. Assume that
 \begin{equation}\label{eq:bd-caputo}
 \sup_{x\in\overline\Omega}
 \big\|\partial_t(U_\e-\gamma(q/\e))(x,\cdot)\big\|_{L^\infty(a-\tau,b)}\le C
 \end{equation}
 with $C$ independent of $\e$. Then, as $\e\to0$,
 \[
 \e^\alpha\partial_t^\alpha U_\e-F_{\partial_t q}(q/\e)\to 0
 \qquad\text{uniformly on }\overline\Omega\times[a,b].
 \]
\end{lemma}

Note the assumption that $U_\e$ is bounded up to the initial time. This is the usual nonlocal feature of Caputo time derivative.

\begin{proof}
 Fix $(x,t)\in\overline\Omega\times[a,b]$ and write $z=q(x,t)/\e$ for simplicity. By the change of variable  $s=(t-\sigma)/\e$ we get 
 \[
 \e^\alpha \partial_t^\alpha U_\e = \e \int_0^{t/\e} \partial_t U_\e(x,t-\e s)s^{-\alpha}\dd s.
 \]
 Fix $L\ge1$ and take $\e$ smaller if needed so that  $\e L<\tau$. For $s\in[0,L]$, set 
 \[
 \Lambda(s):=\frac{q(x,t)-q(x,t-\e s)}\e.
 \]
 Taylor developing gives $\Lambda(s)=\partial_t q(x,t)s+O(\e s^2)$
 and $\Lambda'(s)=\partial_t q(x,t-\e s)=\partial_t q(x,t)+O(\e s)$.
 Splitting the integral at $L$  gives
 \begin{multline}\label{eq:caputo-1}
 \e^\alpha\partial_t^\alpha U_\e(x,t)
 =\int_0^L\gamma'(z-\Lambda(s))\Lambda'(s)s^{-\alpha}\dd s\\
 +\e\int_0^L\partial_t\!\left(U_\e-\gamma(q/\e)\right)(x,t-\e s)s^{-\alpha}\dd s
 +\e\int_L^{t/\e}\partial_t U_\e(x,t-\e s)s^{-\alpha}\dd s .
 \end{multline}
 Since $[t-\e L,t]\subset[a-\tau,b]$, \eqref{eq:bd-caputo} bounds the absolute value of the second term by $C\e L^{1-\alpha}/(1-\alpha)$.
 The last contribution in \eqref{eq:caputo-1} can be bounded by an integration by parts
 \[
 \left|\e \int_L^{t/\e} \partial_t U_\e(x,t-\e s)s^{-\alpha}\dd s \right|\le 2\|U_\e\|_\infty L^{-\alpha}.
 \]
 Since $\gamma'$ and $\gamma''$ are bounded, the two Taylor estimates for $\Lambda$ show that
 \[
 \left|\int_0^L\!
 \big[\gamma'(z-\Lambda(s))\Lambda'(s)
 -\gamma'(z-\partial_t q(x,t)s)\partial_t q(x,t)\big]
 s^{-\alpha}\dd s\right|\le C\e L^{3-\alpha}.
 \]
 For every  $v$, monotonicity of $s\mapsto z-vs$ and $\int_\R\gamma'=2$ give
 \[
 \int_L^\infty |v|\gamma'(z-vs)s^{-\alpha}\dd s\le 2L^{-\alpha}.
 \]
 Taking $v=\partial_t q(x,t)$ in \eqref{eq:F-signed}, we obtain
 \[
 \left|\e^\alpha\partial_t^\alpha U_\e(x,t)-F_{\partial_t q(x,t)}(z)\right|
 \le C\big(\e L^{3-\alpha}+L^{-\alpha}\big).
 \]
 We conclude the proof letting $\e\to0$ for fixed $L$ and then $L\to\infty$.
\end{proof}

\section{Barrier estimates}\label{sec:barrier}

From now on $u_\e$ denotes the solution of Theorem~\ref{thm:main}. Let $\mathcal O^-$ and $\mathcal O^+$ be the largest  open subsets of $\R^N\times[0,\infty)$ on which $u_\e$ converges locally uniformly to $-1$ and $1$, respectively. Lemma~\ref{lem:initial}  will then show that both are non-empty (and that their slice at time $t=0$ is $E_0$ and $\R^{N}\setminus \overline{E_0}$, respectively).

\subsection{Interior decay}

We need to deduce first an interior estimate, which will be used to compare the solution to \eqref{eq:tfAC} and a suitable smooth barrier in the final argument. 
\begin{lemma}\label{lem:relax}
 For every compact $K\subset\mathcal O^-\cap\{t>0\}$ there is $C>0$ such that
 \[
 0\le u_\e+1\le C\e^{1+\alpha}\qquad\text{on }K
 \]
 for $\e$ sufficiently small. The analogous estimate holds for $1-u_\e$ on  $\mathcal O^+\cap\{t>0\}$.
\end{lemma}

\begin{proof}
We only prove the estimate on $\mathcal O^-$. The positive-phase estimate follows by symmetry. By a finite covering, it suffices to work on a cylinder $\overline Q_R\times[a,b]\subset\mathcal
 O^-\cap\{t>0\}$, where $Q_R=(-R,R)^N$ up to translation, and to estimate on $\overline
 Q_{R/2}\times[a+\tau,b]$ with $0<\tau<b-a$. Since $W''(-1)=2$ and $u_\e\to-1$ uniformly on the larger
 cylinder, $w=u_\e+1$ satisfies
\begin{equation}\label{eq:lin-eq}
     \e^{\alpha-1}\partial_t^\alpha w-\Delta w+\e^{-2}w\le0
 \qquad\text{in } Q_R\times(a,b)
\end{equation}
 for small $\e$. In coordinates centered at the cube, set
 \[
 B_\e(x,t):=3\sum_{i=1}^N\frac{\cosh(x_i/\e)}{\cosh(R/\e)}.
 \]
The function $B_\e$ satisfies $-\Delta B_\e+\e^{-2}B_\e=0$ and $B_\e\ge3$ on $\partial Q_R$. Choose a smooth nonnegative function $\theta$ with $\theta=3$ on $[0,a]$ and $\theta=0$ on $[a+\tau,\infty)$. Since $\partial_t^\alpha\theta$ is bounded independently of $\e$, the function $B_\e+\theta+C\e^{1+\alpha}$ is a supersolution of \eqref{eq:lin-eq} for $C\ge\|\partial_t^\alpha\theta\|_{L^\infty(0,b)}$.
As $w\le2$, Lemma~\ref{lem:comparison} yields $w\le B_\e+\theta+C\e^{1+\alpha}$. On $\overline{Q}_{R/2}\times[a+\tau,b]$, $B_\e$ is exponentially small for $\e\to 0$ and $\theta=0$, concluding the proof. 
\end{proof}

\subsection{Local distance barriers}

The following proposition 
compares $u_\e$ with a smooth
strict supersolution of the pMCF.
We denote  $Q=\overline\Omega\times[a,b]$  for  $0<a<b$. The parabolic boundary of the cylinder $Q$ will be denoted in the following by 
\[
\partial_p Q=(\overline\Omega\times\{a\})\cup(\partial\Omega\times[a,b]).
\]

\begin{proposition}\label{prop:barrier}
 
 Let $q$ be of class $C^2$ in an open neighbourhood of $Q$. Suppose that for some $r,\delta>0$ it holds 
 \begin{equation}\label{eq:strict}
 |\nabla q|=1,\qquad \cb G(\partial_t q)-\Delta q\ge\delta
 \qquad\text{on }Q\cap\{|q|\le r\}.
 \end{equation}
 Then, if $\{q\le0\}\cap\partial_p Q\subset\mathcal O^-$, it holds 
 \[
 u_\e\to-1, \qquad \text{ locally uniformly in } Q\cap \{q<0\}.
 \]
\end{proposition}

\begin{proof}
Let $Q'$ be an open neighbourhood of $Q$ where $q\in C^2$. 
 Choose $\beta>0$ sufficiently small so that
 \begin{equation}\label{eq:margin}
 m:=\inf_{z\in\R}\big(\delta\gamma'(z)+\beta W''(\gamma(z))\big)>0.
 \end{equation}
 This can be done since  $W''(\gamma)$ is bounded away from zero for all sufficiently large $|z|$  and $\gamma'$ is locally strictly positive.

 \noindent \textit{Step 1: Interior supersolution inequality}. 
 Let $a_\pm(x,t)$ be smooth functions on $Q'$ approximating
 $((\partial_t q)_\pm)^\alpha$  on $Q$. On $Q'$, set
 \begin{equation}\label{eq:barrier}
 \begin{split}
      &P(x,t,z)=a_+(x,t)p(z)-a_-(x,t)p(-z),\\
    &U_\e(x,t)=\gamma(q/\e)+\e P(x,t,q/\e)+\e\beta.
 \end{split}
 \end{equation}
 We need  to show that $U_\e$ is a supersolution to \eqref{eq:tfAC}.

 To do so, in order to compute the Caputo derivative we need to  extend $U_\e$ up to time $t=0$. We use a uniformly bounded, absolutely continuous in time extension of $U_\e$ that
 agrees with \eqref{eq:barrier} on  $[a-\tau,b]$ for some $\tau>0$. With a slight abuse of notation, we  still denote the extension by
 $U_\e$.
 
 The term $\e^\alpha\partial_t^\alpha U_\e$ can be estimated as follows. Set $z=q/\e$ for simplicity in the following.  Since $q\in C^2(Q')$, by the very definition \eqref{eq:barrier} and the bounds on $p,p'$ of Lemma~\ref{lem:p} we deduce that  $\partial_t (U_\e-\gamma(z))$ 
 is uniformly bounded on $Q$ and on $\overline{\Omega}\times[a-\tau,a]$. Therefore,  Lemma~\ref{lem:caputo} implies that 
 \[
 |\e^\alpha\partial_t^\alpha U_\e- F_{\partial_t q}(z)|\to 0,\qquad \text{as }\e\to 0.
 \]
 We now focus on the spatial part. We compute  
\begin{multline*}
 \Delta U_\e
 =\frac{|\nabla q|^2}{\e^2}\gamma''(z)
 +\frac{\Delta q}{\e}\gamma'(z)
 +\frac{|\nabla q|^2}{\e}\partial_z^2P(x,t,z)
 +\Delta q\,\partial_z P(x,t,z)\\
 +2\nabla q\cdot\nabla_x\partial_z P(x,t,z)
 +\e\Delta_x P(x,t,z).
\end{multline*}
Moreover, by Taylor's formula and the identity
$W'(\gamma)=\gamma''$, we have
\[
 \e^{-1}W'(U_\e)
 =\e^{-1}\gamma''(z)
 +W''(\gamma(z))(P(x,t,z)+\beta)+O(\e).
\]
Since $P$ and its derivatives up to order two are
bounded by Lemma \ref{lem:p}, combining the above identities yields
\begin{align*}
 -\e\Delta U_\e+\e^{-1}W'(U_\e)
 ={}&\frac{1-|\nabla q|^2}{\e}\gamma''(z)
 -\Delta q\,\gamma'(z)\\
 &-|\nabla q|^2\partial_z^2P(x,t,z)
 +W''(\gamma(z))(P(x,t,z)+\beta)+O(\e).
\end{align*}
By assumption, the first term on the right-hand side
is zero on $\{|q|\le r\}$, whereas on $\{|q|>r\}$
the exponential decay of $\gamma''$ implies that the term vanishes as $\e\to 0$. 
Similarly, by the 
decay of $p''$  we can replace the term $|\nabla q|^2\partial_z^2P$ by $\partial_z^2P$ up to errors vanishing as $\e\to 0$. 
Consequently,
\begin{equation*}
 -\e\Delta U_\e+\e^{-1}W'(U_\e)
 =-\Delta q\,\gamma'(z)
 -\partial_z^2P(x,t,z)+W''(\gamma(z))(P(x,t,z)+\beta),
\end{equation*}
up to errors vanishing as $\e\to 0$, 
uniformly in $Q$.

We now exploit the equation satisfied by the corrector
$p$. Recalling that
\[
 P(x,t,z)=a_+(x,t)p(z)-a_-(x,t)p(-z),
\]
using \eqref{eq:p} and the fact that $\gamma'$ and $W''(\gamma(\cdot))$ are even, we obtain
\begin{equation*}
 -\partial_z^2P+W''(\gamma)P
 =\cb(a_+-a_-)\gamma'(z)-a_+F_1(z)+a_-F_1(-z).
\end{equation*}
Write
\[
\eta=\max\Big\{\sup_Q|a_+-((\partial_t q)_+)^\alpha|,\ \sup_Q|a_--((\partial_t q)_-)^\alpha|\Big\}.
\]
By  the identity
\eqref{eq:F-signed-2}, we have
\begin{equation*}
\begin{split}
 &a_+-a_-=G(\partial_t q)+O(\eta),\\
 &a_+F_1(z)-a_-F_1(-z)
 =F_{\partial_t q}(z)+O(\eta),
 \end{split}
\end{equation*}
where the error terms are uniform in $(x,t,z)$.
Therefore,
\[
 -\partial_z^2P+W''(\gamma)P
 =\cb G(\partial_t q)\gamma'(z)
 -F_{\partial_t q}(z)+O(\eta).
\]

Combining all the identities above  we arrive at  
\begin{equation}\label{eq:supersol-Q}
 \e\mathcal L_\e U_\e
 = \big(\cb G(\partial_t q)-\Delta q\big)
       \gamma'(z)
 +\beta W''(\gamma(z))+O(\eta)+o_\e(1),
\end{equation}
uniformly in $Q$, where $o_\e(1)\to0$ as $\e\to0$
for every fixed $\eta>0$.

\noindent\textit{Step 2: Lateral boundary and conclusion.}
In order to apply Lemma~\ref{lem:comparison}, we need
to ensure that
\[
 u_\e\le U_\e
 \quad\text{on }\overline\Omega\times[0,a]
 \quad\text{and on }\partial\Omega\times[a,b].
\]
Since $\{q\le0\}\cap\partial_p Q\subset\mathcal O^-$,
compactness of $\partial_p Q$ and openness of $\mathcal O^-$ give
$h>0$ with $\{q\le h\}\cap\partial_p Q\subset\mathcal O^-$.
Similarly, possibly taking  $h$ smaller, we can find  
$\tau>0$, with $a-\tau>0$, such that
\[
 K:=\{q\le h\}\cap
 \Big((\partial\Omega\times[a,b])
 \cup(\overline\Omega\times[a-\tau,a])\Big)
 \subset\mathcal O^-.
\]
Notice that $K$  satisfies the assumptions of 
Lemma~\ref{lem:relax}. Thus, for $\e$ small
\begin{equation}\label{eq:boundary-relax}
 u_\e\le-1+C\e^{1+\alpha}
 \qquad\text{on }K.
\end{equation}  

We now establish two lower bounds for the barrier $U_\e$ and compare them with \eqref{eq:boundary-relax}.  
First, by the uniform decay of $P$ as $|z|\to\infty$, it follows that
\[
 U_\e\ge-1+\e\beta/2
 \qquad\text{for  }|q|\ge M\e,
\]
for $M$ sufficiently large, depending on $\beta$. On $\{|q|\le M\e\}$, since $|\gamma|<1$ and $\|P\|_\infty\le C$, by choosing $\e$ small (depending on $\beta$), we get the same bound.   Thus,
\begin{equation}\label{eq:barrier-lower}
 U_\e\ge-1+\e\beta/2
 \qquad\text{on }\overline\Omega\times[a-\tau,b].
\end{equation}

Secondly, on $\{q\ge h\}$, by the exponential
convergence of $\gamma$ to $1$ and the uniform
decay of $P$ as $|z|\to \infty$, for $\e$ small enough it holds 
\begin{equation}\label{eq:barrier-upper-phase}
 U_\e\ge
 1- C\exp(-\sqrt2 h/\e)
 -\e o_\e(1)+\e\beta\ge1+\e\beta/2
 \qquad\text{on }\{q\ge h\},
\end{equation}
where $o_\e(1)\to0$ as $\e\to 0$ for fixed $\eta$.

Combining \eqref{eq:boundary-relax} with
\eqref{eq:barrier-lower}, and recalling that
$\alpha>0$, we obtain
\[
 u_\e\le-1+C\e^{1+\alpha}
 \le-1+\e\beta/2\le U_\e
 \qquad\text{on }K.
\]
On the remaining region where $q>h$, the ordering
follows directly from \eqref{eq:barrier-upper-phase}
and the bound $u_\e\le1$. Consequently,
\[
 u_\e\le U_\e
 \quad\text{on }
 (\partial\Omega\times[a,b])
 \cup(\overline\Omega\times[a-\tau,a]).
\]

It remains to extend the barrier to the time
interval $[0,a-\tau]$. To this end, let
$\zeta\in C^\infty([0,b];[0,1])$ be such that
$\zeta=0$ on $[0,a-\tau]$ and $\zeta=1$ on
$[a-\tau/2,b]$, and define
\[
 \widetilde U_\e(x,t)=  \zeta(t)U_\e(x,t)+2(1-\zeta(t)).
\]
In particular,
\[
 u_\e\le\widetilde U_\e
 \qquad\text{on }\overline\Omega\times[0,a].
\]
Moreover, $\widetilde U_\e=U_\e$ on
$\overline\Omega\times[a-\tau/2,b]$. Applying
Lemma~\ref{lem:caputo} with $\tau/2$ gives \eqref{eq:supersol-Q} for $\widetilde U_\e$ as well.
On $\{|q|\le r\}\cap Q$, the sum of the first two terms on the
right-hand side of \eqref{eq:supersol-Q} is at least $m$ by
\eqref{eq:strict} and \eqref{eq:margin}. On $\{|q|>r\}\cap Q$,
the first term tends uniformly to zero and the second tends
uniformly to $2\beta$. We then choose the smooth approximations and take $\e$ small  so that 
\[
    \mathcal L_\e\widetilde U_\e\ge0\qquad \text{ on }Q.
\]
By
Lemma~\ref{lem:mild-weak} and Lemma~\ref{lem:comparison}, we obtain
\[
 u_\e\le\widetilde U_\e=U_\e
 \qquad\text{on }Q.
\]
Finally, for every compact set
$K'\subset Q\cap\{q<0\}$, there exists $\sigma>0$
such that $q\le-\sigma$ on $K'$. Hence
\[
 0\le u_\e+1
 \le U_\e+1
 \le1+\gamma(-\sigma/\e)
     +\e(\|P\|_\infty+\beta)
 \to0
\]
uniformly on $K'$. This concludes the proof.

\end{proof}

\subsection{The initial phases}

We now identify the initial phases of $\mathcal O^\pm$. Recall that $E_0$ is a bounded open set.

\begin{lemma}\label{lem:initial}
 It holds $E_0\times\{0\}\subset\mathcal O^-$ and $(\R^N\setminus\overline E_0)\times\{0\}\subset\mathcal
 O^+$. Moreover, for  every $T>0$ there exists $R>0$ such that  $u_\e\to 1$   uniformly  in $(\R^N\setminus\overline{B_R})\times[0,T]$. 
\end{lemma}
 
\begin{proof}
Fix $\overline B_R(y)\subset E_0$. We construct a supersolution on $B_{2R}(y)$ and assume $y=0$ for simplicity. Set
\[
 d(x)=|x|-R,\qquad r=R/8,
\]
and let $\eta$ be a smooth, odd, nondecreasing function
such that $\eta(s)=s$ for $|s|\le r$,
$\eta'=0$ for $|s|\ge 2r$, and $0\le\eta'\le1$.

For $T>0$ to be specified below, we consider the
barrier
\[
 U_\e(x,t)=\gamma(q(x,t)/\e)+\e\beta,
 \qquad q(x,t)=\eta(d(x))+t^\alpha,
\]
on $\overline B_{2R}\times[0,T]$.
Here $\beta>0$ will be chosen sufficiently small. Note that the function $q$ is globally  smooth in space and for every $t>0$. It is absolutely continuous in time up to  $t=0$.

\noindent\textit{Step 1: Supersolution.} Assume that $T^\alpha<r/4$ and  set $z=q(x,t)/\e$. We claim that for $\e$ sufficiently small it holds  
\begin{equation}\label{eq:initialmemory}
 \e^\alpha\partial_t^\alpha\gamma(q/\e)
 \ge \frac{e^{-\sqrt2}}{1-\alpha}(\alpha T^{\alpha-1})^\alpha \gamma'(q/\e)
 \qquad \text{for }0<t\le T.
 \end{equation}
Performing the change of variable $\lambda=(t^\alpha-s^\alpha)/\e$ we obtain
\[
 \e^\alpha\partial_t^\alpha\gamma(q/\e)
 =
 \e^\alpha\int_0^{t^\alpha/\e}
 \frac{\gamma'(z-\lambda)}
 {(t-(t^\alpha-\e\lambda)^{1/\alpha})^\alpha}
 \dd\lambda.
\]
We distinguish two cases. Assume first  $t^\alpha/\e\ge1$. By concavity, $t^\alpha-s^\alpha\ge \alpha T^{\alpha-1}(t-s)$ for every $0\le s\le t\le T$. Therefore
\[
 \e^\alpha\partial_t^\alpha\gamma(q/\e)
 \ge (\alpha T^{\alpha-1})^\alpha\int_0^1
 \gamma'(z-\lambda)\lambda^{-\alpha}\dd\lambda.
\]
Moreover, recalling that
$|\gamma''/\gamma'|\le\sqrt2$, we have \begin{equation}\label{eq:tail-comp}
    \gamma'(z-\lambda)\ge
 e^{-\sqrt2}\gamma'(z),\qquad \text{for }0\le\lambda\le1.
\end{equation}
We thus conclude 
\eqref{eq:initialmemory} in this case.

If instead $t^\alpha/\e<1$, the  estimate \eqref{eq:tail-comp}
holds on $(0,t^\alpha/\e)$ and thus, using the obvious bound  $(t-s)^{-\alpha}\ge t^{-\alpha}$, we get  
\begin{equation*}
 \e^\alpha\partial_t^\alpha\gamma(q/\e)
 \ge   e^{-\sqrt2}\e^{\alpha-1}\gamma'(z).
\end{equation*}
Since $\alpha<1$, this also implies
\eqref{eq:initialmemory} for sufficiently small $\e$.

We now compute
\begin{align*}
 \e\mathcal L_\e U_\e
 ={}&\e^\alpha\partial_t^\alpha\gamma(q/\e)
 +\frac{1-|\nabla q|^2}{\e}\gamma''(z)\\
 &-\Delta q\,\gamma'(z)
 +\beta W''(\gamma(z))+O(\e).
\end{align*}
On $\{|d|\le r\}$ we have $|\nabla q|=1$ and $\Delta q\le\frac{N-1}{R-r}$.
Thus, provided 
\begin{equation}\label{eq:initial-radius-time}
 T^\alpha<\frac r4,\qquad
 \delta:=\frac{e^{-\sqrt2}}{1-\alpha}
         (\alpha T^{\alpha-1})^\alpha-\frac{N-1}{R-r}>0,
\end{equation}
we obtain from \eqref{eq:initialmemory}
\[
 \e\mathcal L_\e U_\e
 \ge\delta\gamma'(z)+\beta W''(\gamma(z))+O(\e).
\]
Choosing $\beta$ as in \eqref{eq:margin}, the
right-hand side is strictly positive for small $\e$.

On the other hand, on $\{|d|>r\}$ we have
$|q|\ge3r/4$. Hence, by the exponential decay of
$\gamma'$ and $\gamma''$ and the convergence
$W''(\gamma(z))\to2$ as $|z|\to\infty$, we obtain
\[
 \e\mathcal L_\e U_\e\ge 2\beta+o(1),
\]
where we also used the nonnegativity of the Caputo
term. We conclude that $U_\e$ is a supersolution
whenever \eqref{eq:initial-radius-time} holds and
$\e$ is sufficiently small.

\noindent\emph{Step 2: Comparison.}
Since $B_R\subset E_0$ it holds  $d_{E_0}\le d$.
Moreover, $\eta(d)\ge d$ on $\{d\le r\}$.
Consequently, by monotonicity of $\gamma$,
\[
 u_\e(\cdot,0)
 =\gamma(d_{E_0}/\e)
 \le\gamma(\eta(d)/\e)
 \le U_\e(\cdot,0)
 \qquad\text{on }\{d\le r\}.
\]
On $\{d> r \}$ and on $\partial B_{2R}\times [0,T]$, we have $q\ge r$.
Therefore, by the exponential convergence of
$\gamma$ to $1$, for $\e$ small enough it holds 
\[
 U_\e\ge\gamma(r/\e)+\e\beta\ge1\ge u_\e.
\]
By Lemma~\ref{lem:comparison}, it follows that
$u_\e\le U_\e$ in $B_{2R}\times[0,T]$.
In particular, on $\overline B_{R/2}$ we have
$d\le-R/2$ and therefore
\[
 q\le-r+T^\alpha\le-3r/4.
\]
Consequently,
\begin{equation}\label{eq:initial-ball-estimate}
 0\le u_\e+1
 \le 1+\gamma\left(-\frac{3r}{4\e}\right)+\e\beta
 \qquad\text{on }\overline B_{R/2}\times[0,T].
\end{equation}

\smallskip
\noindent\emph{Step 3: Conclusion.}
For every fixed $R>0$, conditions
\eqref{eq:initial-radius-time} are satisfied by
choosing $T>0$ sufficiently small.
Thus, covering any compact subset $K\subset E_0$
by finitely many balls of the form $B_{R/2}(y)$,
with $\overline B_R(y)\subset E_0$, and applying
\eqref{eq:initial-ball-estimate}, we obtain the
first assertion. The second one is analogous. 

Finally, fix an arbitrary $T>0$. Observe that
conditions \eqref{eq:initial-radius-time} can now
be satisfied by choosing $R$ sufficiently large.
Since $E_0$ is bounded, there exists $M>0$ such that
$\overline E_0\subset B_M$. Hence, for every
$|y|\ge M+R$, we have
\[
 \overline B_R(y)\subset
 \R^N\setminus\overline E_0.
\]
Applying \eqref{eq:initial-ball-estimate} to
$-u_\e$ on each of these balls, we obtain
\[
 \sup_{\substack{|y|\ge M+R\\0\le t\le T}}
 (1-u_\e(y,t))
 \le 1+\gamma\left(-\frac{3r}{4\e}\right)+\e\beta
 \to0.
\]
This proves the last assertion and concludes
the proof.
\end{proof}

\section{Proof of the main result}
\label{sec:proof-main}

In this section we conclude the proof of the main result of the note. We use comparison with smooth barriers as in \cite{EvaSonSou} and pass from a smooth test function to a local signed distance. We refer for instance to \cite[p. 261]{BDL03}.

\begin{proof}[Proof of Theorem~\ref{thm:main}]

Consider
\[
 v^*=1-2\chi_{\mathcal O^-},\qquad v_*=-1+2\chi_{\mathcal O^+}.
\]
The two functions are upper and lower semicontinuous, respectively. We show that $v^*$ is a subsolution of
\eqref{eq:ls}. The proof for $v_*$ is analogous.

Let $\varphi$ be an admissible test as in Definition~\ref{def:admissible}, touching $v^*$ from above at $(x_0,t_0)$ with $t_0>0$.
If $v^*(x_0,t_0)=-1$, it is locally constant there since $\mathcal O^-$ is open, and the inequality follows. We may thus assume $v^*(x_0,t_0)=1$. Adding a constant to the test, we take $\varphi(x_0,t_0)=1$.

\smallskip
\noindent\textit{Case 1.} We first consider the case 
\[
    \nabla \varphi(x_0,t_0)\neq 0.
\]
If the subsolution inequality fails, then at $(x_0,t_0)$
\[
 \cb G\!\left(\frac{\partial_t\varphi}{|\nabla\varphi|}\right)
 -\Div\frac{\nabla\varphi}{|\nabla\varphi|}>0.
\]
We may make the contact strict by adding $|x-x_0|^4+(t-t_0)^2$ to the test, without changing its time derivative, spatial gradient or spatial Hessian at the contact point. For this nonzero-gradient argument, the gradient remains nonzero in a small neighbourhood of the contact point. For $h$ close to zero, let $d^h$
be the local signed distance to the level surface $\{\varphi(\cdot,t)=1+h\}$, negative on the sublevel side.
Normal coordinates give a $C^1$ nearest-point projection onto the surface on a common space--time
neighbourhood. The spatial gradient of $d^h$ is the unit normal at the nearest point, and $\partial_t d^h$
is the inward normal velocity there. These quantities are $C^1$ by the local $C^2$ graph representation of
the surface, so $d^h$ is $C^2$. On the surface (with all quantities evaluated at the same point),
\[
 \partial_t d^h=\frac{\partial_t\varphi}{|\nabla\varphi|},\qquad
 \Delta d^h=\Div\frac{\nabla\varphi}{|\nabla\varphi|}.
\]
The first identity follows by differentiating the level condition, and the second by taking the tangential
divergence of the unit normal. The normal coordinates and these derivatives depend continuously on $h$. Thus
for a sufficiently small cylinder $Q=\overline B_r(x_0)\times[t_0-\tau,t_0]$ and $h$ close to zero, $d^h$
satisfies \eqref{eq:strict} throughout $Q$.

Since the contact is strict, $\varphi-v^*$ has a positive minimum on $\partial_p Q$. Choose $h>0$ smaller
than this minimum and sufficiently small for the preceding construction. Then $\{d^h\le0\}\cap\partial_p
Q\subset\mathcal O^-$, since at a point of the parabolic boundary with $v^*=1$ one has $\varphi>1+h$. By
continuity, compactness of the lateral boundary at $t_0$ and openness of $\mathcal O^-$, the inclusion
persists if $Q$ is extended slightly beyond $t_0$. The strict differential inequality also persists.
Applying Proposition~\ref{prop:barrier} on the extended cylinder gives $(x_0,t_0)\in\mathcal O^-$, because
$d^h(x_0,t_0)<0$ and the point is interior to the cylinder. This contradicts $v^*(x_0,t_0)=1$.

\smallskip
\noindent\textit{Case 2.}
We  assume 
\[
\nabla
\varphi(x_0,t_0)=0.
\]
Suppose for contradiction that $\partial_t\varphi(x_0,t_0)>0$.
Choose $k>0$ with $\cb k^\alpha>4(N-1)$ and set
\[
 \tau=\frac{r^{1+1/\alpha}}{8k},\qquad
 R(t)=\tfrac34 r-kr^{-1/\alpha}(t-t_0+\tau),
 \qquad t_0-\tau\le t\le t_0+\tau.
\]
Note that $R(t)\in [r/2,3r/4]$. 

For fixed $k$, \eqref{eq:flat} and since $\ell(r)=o(r^{1+1/\alpha})$ by \eqref{eq:prop-ell}
give $\varphi(x,t_0-\tau)<1$ on $\overline B_r(x_0)$ taking $\tau$ small enough. Hence
$\overline B_r(x_0)\times\{t_0-\tau\}\subset\mathcal O^-$. 

As in the proof of Lemma \ref{lem:initial}, consider $\eta$ smooth, odd, nondecreasing with $\eta(s)=s$ for $|s|\le r/8$, with  $\eta'=0$ for $|s|\ge r/4$ and $0\le \eta'\le 1$. Set
\[
 q(x,t)=\eta\big(|x-x_0|-R(t)\big).
\]
Reasoning as in Lemma \ref{lem:initial},  on $\{|q|\le r/16\}$ it holds 
\[
 \cb G(\partial_t q)-\Delta q\ge
 \frac{\cb k^\alpha-4(N-1)}r>0 .
\]
On the parabolic  boundary of $ \overline B_{2r}(x_0)\times[t_0-\tau,t_0+\tau]$, the set $\{q\le0\}$ lies in
$\overline B_r(x_0)\times\{t_0-\tau\}$. Proposition~\ref{prop:barrier} therefore gives $(x_0,t_0)\in\mathcal O^-$.
This contradicts $v^*(x_0,t_0)=1$. We conclude that $v^*$ is a subsolution. Similarly, one can show that $v_*$ is a supersolution.

The conclusion is then a standard corollary of the comparison principle \cite[Theorem 1.7]{IS95}. Let us briefly recall the argument.

For $\delta>0$, geometricity of the level-set equation \cite[Proposition~1.6]{IS95} imply that  the functions 
\[
\overline{\phi}:=\{-1,1-2(\phi)_-/\delta\},\qquad \underline{\phi}:=\min\{1,-1+2(\phi)_+/\delta\},
\]
are solutions to \eqref{eq:ls}.
Moreover, by Lemma~\ref{lem:initial}  it holds $\overline{\phi}\ge v^*$ and $\underline{\phi}\le v_*$ at time  $t=0$.
In order to use the comparison principle of \cite[Theorem 1.7]{IS95} we need to check that this comparison is uniform, as required  by   \cite[equation (1.6)]{IS95}. 

Fir fixed $T>0$, by Lemma~\ref{lem:initial} there exists $R>0$ such that outside $B_R$  it holds both $v^*=v_*=1$ and  $\overline{\phi}(\cdot,0)=1$.
By uniform continuity, $\overline{\phi}(\cdot,s)\to1$ uniformly
outside $B_R$ as $s\to 0$. 
On bounded spatial sets the comparison follows  by semicontinuity and the inequality holding at time $t=0$. 
Thus, by the comparison principle \cite[Theorem 1.7]{IS95} it holds  $\overline{\phi}\ge v^*$ and $\underline{\phi}\le v_*$ for all $t\ge 0$.  Letting $\delta\to0$ gives $\{\phi<0\}\subset\mathcal O^-$ and $\{\phi>0\}\subset\mathcal O^+$, which proves the theorem.

\end{proof}

\noindent\textbf{Acknowledgements.}
The author is supported by the Italian Ministry of University
and Research (MUR) through the FIS 2 project \textbf{SiGmA}: “\textit{Singularities in Geometric
Analysis: Minimal Surfaces and Mean Curvature Flows}”, project code FIS-2023-02962
(CUP G53C25000120001).  The author is a member of INdAM-GNAMPA.

\smallskip

\noindent\textbf{AI usage statement.}
Large language models were used for developing the 
strategy laid out by the author, especially in gathering the technical material of Section \ref{sec:prelim} and for the computations of Section \ref{sec:barrier}.
The note, including all its statements and proofs, has been written solely by the author. ChatGPT 6 has been used in support of the final proofreading.

\printbibliography

\end{document}